\documentclass{amsart}
 
\usepackage[all]{xy}
\usepackage{graphicx}
\usepackage{amsmath,amsxtra,amssymb,latexsym, amscd,amsthm, enumerate}

\usepackage{tikz}
\usepackage{ytableau}
\usepackage{float} 

\definecolor{red}{RGB}{255, 0, 0}
\definecolor{orange}{RGB}{255, 165, 0}
\definecolor{yellow}{RGB}{255, 255, 0}
\definecolor{chartreuse}{RGB}{127, 255, 0}
\definecolor{green}{RGB}{0, 255, 0}
\definecolor{springgreen}{RGB}{0, 255, 127}
\definecolor{cyan}{RGB}{0, 255, 255}
\definecolor{azure}{RGB}{0, 127, 255}
\definecolor{blue}{RGB}{0, 0, 255}
\definecolor{violet}{RGB}{127, 0, 255}

\usepackage{indentfirst}
\usepackage[mathscr]{eucal}
\usepackage[pagebackref=true]{hyperref}

\newtheorem{thm}{Theorem}[section]
\newtheorem{cor}[thm]{Corollary}
\newtheorem{lem}[thm]{Lemma}

\theoremstyle{definition}

\newtheorem{defn}[thm]{Definition}
\newtheorem{exam}[thm]{Example}

\newtheorem{rem}[thm]{Remark}

\numberwithin{equation}{section}

\DeclareMathOperator{\Tor}{Tor}

\DeclareMathOperator{\pd}{pd}

\def\k {\mathrm{k}}

\usepackage{color}

\begin{document}

\title{Betti numbers of skew Ferrers ideals}

\author{Do Trong Hoang}
\address{Faculty of Mathematics and Informatics, Hanoi University of Science and Technology, 1 Dai Co Viet, Hai Ba Trung, Hanoi, Vietnam.}
\email{hoang.dotrong@hust.edu.vn}

\author{Thanh Vu}
\address{Institute of Mathematics, VAST, 18 Hoang Quoc Viet, Hanoi, Vietnam}
\email{vuqthanh@gmail.com}


\date{}

\dedicatory{}
\commby{}

\begin{abstract}
We give an explicit formula for the graded Betti numbers of skew Ferrers ideals as sums of binomial coefficients indexed by induced matchings of the corresponding skew diagrams. The coefficients are determined by a natural hook statistic on the diagram. As a consequence, we derive a determinantal formula for the Betti polynomial in terms of the two defining partitions. Moreover, we show that the endpoints of the strands in the graded Betti table form a concave sequence.
\end{abstract}

\maketitle
\section{Introduction} 
Let $\k$ be a field, and let $\lambda=(\lambda_1,\ldots,\lambda_n)$ and $\mu=(\mu_1,\ldots,\mu_n)$ be partitions such that $\mu\subseteq\lambda$, where we allow some of the parts of $\mu$ to be zero and assume that all parts of $\lambda$ are positive. We write $m=\lambda_1$ and consider the skew diagram
\[
D=\lambda/\mu =\{(i,j)\mid 1\leq i\leq n,\ \mu_i<j\leq\lambda_i\}.
\]
The associated skew Ferrers ideal is the squarefree monomial ideal
\[
I_D=I_{\lambda/\mu} =(x_i y_j\mid (i,j)\in D) \subseteq S=\k[x_1,\ldots,x_n,y_1,\ldots,y_m].
\]
For a finitely generated graded $S$-module $N$, its graded Betti numbers are defined by
\[
\beta_{p,d}(N) =\dim_{\k}\Tor_p^S(\k,N)_d.
\]
The graded Betti numbers encode important homological information about $N$, including its projective dimension and regularity. Corso and Nagel initiated a systematic study of Ferrers ideals and described their minimal free resolutions and algebraic properties \cite{CN}. In particular, they obtained explicit formulas for their Betti numbers \cite[Theorem 2.1]{CN}. A natural generalization of Ferrers diagrams is given by skew shapes; we refer to \cite{Ful} for background on partitions and Young diagrams. Nagel and Reiner \cite{NR} developed a combinatorial approach to the Betti numbers of monomial ideals associated with shifted skew shapes. In particular, for skew Ferrers ideals, they obtained descriptions of the multigraded Betti numbers in terms of rectangular decompositions \cite[Theorem 2.14 and Corollary 2.15]{NR}. Hoang \cite{H} studied the extremal Betti numbers of edge ideals of  skew Ferrers graphs and obtained an explicit formula for the extremal Betti number in this setting. 

Skew Ferrers ideals are also closely related to binomial edge ideals: they arise as initial ideals of binomial edge ideals of closed graphs. Ene, Herzog, and Hibi \cite{EHH} conjectured that the graded Betti numbers of a closed binomial edge ideal coincide with those of its lexicographic initial ideal; they proved this equality when the binomial edge ideal is Cohen--Macaulay. De Alba and Hoang studied extremal Betti numbers in this setting \cite{dAH}. Peeva \cite{P} proved the conjecture for all closed graphs and provided a description of the multigraded Betti numbers of the initial ideals in terms of admissible monomials.

In this paper, we develop a different combinatorial description of the graded Betti numbers of skew Ferrers ideals. Our main result expresses these numbers as sums of binomial coefficients indexed by induced matchings in the skew diagram, with coefficients determined by a natural hook statistic associated with the boxes of the diagram. To state our main result, we introduce some notation. An \emph{induced matching} of size $r$ in $D$ is a collection of $r$ boxes lying in distinct rows and distinct columns such that the subdiagram determined by these rows and columns contains exactly the chosen $r$ boxes. This corresponds to an induced matching in the bipartite graph associated with $D$; thus, we state everything in terms of skew shapes and partitions without introducing graph-theoretic terminology here. We denote by $\mathcal{M}_r(D)$ the set of induced matchings of size $r$, and set
\[
\mathcal{M}_0(D)=\{\emptyset\}, \qquad \mathcal{M}(D)=\bigcup_{r\geq 0}\mathcal{M}_r(D).
\]
We also write $\operatorname{mat}(D)$ for the maximum size of an induced matching in $D$.

Let $\mu'$ denote the conjugate partition of $\mu$, so that
\[
\mu_j'=\big|\{a\mid \mu_a\geq j\}\big|.
\]
For a box $c=(i,j)\in D$, define its hook number by
\[
h_D(c)=\lambda_i-j+i-1-\mu_j'.
\]
Geometrically, this counts the boxes to the right of $c$ in its row together with the boxes above $c$ in its column, excluding $c$ itself. For an induced matching $M\in \mathcal{M}_r(D)$, we define
\[
h_D(M)=\sum_{c\in M}h_D(c).
\]
Our first main result gives an explicit formula for all the graded Betti numbers of a skew Ferrers ideal, where throughout we use the convention that $\binom{a}{b} = 0$ if $b < 0$ or $b > a$.

\begin{thm} \label{thm_betti_formula}
For every $p\geq 0$ and $r\geq 1$, we have
\[
\beta_{p,p+r+1}(I_D) = \sum_{M\in \mathcal{M}_r(D)} \binom{h_D(M)}{p-r+1}.
\]
\end{thm}

\begin{exam}
Let $\lambda=(5,5,4,4)$ and $\mu=(2,1,1,0)$, and consider the skew Ferrers diagram $D=\lambda/\mu$. We illustrate the hook statistic for the box $c=(4,2)$. Since $\mu'_2=1$, we have
\[
h_D(c)=\lambda_4-2+4-1-\mu'_2 =4-2+3-1=4.
\]
Indeed, the hook associated with $c$ consists of the two boxes to its right in the fourth row and the two boxes above it in the second column, excluding $c$ itself. Thus, the hook contains exactly four boxes, as illustrated below.
\begin{figure}[H]
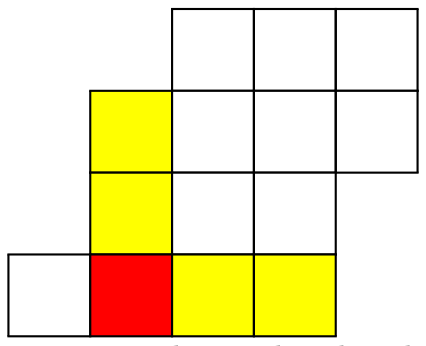

\centering
\begin{ytableau}
\none & \none & *(white) & *(white) & *(white) \\
\none & *(yellow) & *(white) & *(white) & *(white) \\
\none & *(yellow) & *(white) & *(white) & \none \\
*(white) & *(red) & *(yellow) & *(yellow) & \none
\end{ytableau}
\caption{The hook associated with the box $c=(4,2)$ in
the skew diagram $\lambda/\mu$.}
\label{fig:hook-statistic}
\end{figure}
\end{exam}

The proof relies on Betti splittings. More precisely, we show that each box of the skew diagram determines a splitting edge, allowing us to recursively compute the Betti numbers. We refer to Section~\ref{sec_betti} for the details of this argument.

We next use the hook formula to obtain a determinantal expression for the Betti polynomial of $S/I_D$. Define
\[
P_D(s,t) = \sum_{p,d\geq 0}\beta_{p,d}(S/I_D)s^pt^d.
\]
For an indeterminate $q$, let $K_D(q)$ be the $n\times n$ matrix whose $(i,k)$-entry is
\[
\big(K_D(q)\big)_{ik} = \sum_{\mu_k<j\leq\lambda_i} q^{\lambda_i-j+k-1-\mu_j'}.
\]
Our second main result is the following determinantal formula.

\begin{thm} \label{thm:determinant}
The Betti polynomial of $S/I_D$ is given by
\[
P_D(s,t) = \det\big(\operatorname{Id}_n+st^2K_D(1+st)\big).
\]
\end{thm}

Besides providing a compact expression for the entire Betti polynomial, this formula has consequences for the shape of the Betti table. Recall that the $r$-th strand of the graded Betti table of $S/I_D$ consists of the Betti numbers $\beta_{p,p+r}(S/I_D)$. For each $0\leq r\leq \operatorname{mat}(D)$, define the endpoint of the $r$-th strand by
\[
p_r = \max\{p\mid \beta_{p,p+r}(S/I_D)\neq 0\}.
\]
The endpoints measure the lengths of the nonzero strands of the Betti table. Our final result establishes a concavity property for this sequence.

\begin{thm} \label{thm:concavity}
For each $0\leq r\leq \operatorname{mat}(D)$, the support of the $r$-th strand of $S/I_D$ is
\[
S_r=[r,p_r]\cap\mathbb Z.
\]
Moreover, the right endpoints of these strands form a concave and log-concave sequence; that is,
\[
2p_r\geq p_{r-1}+p_{r+1} \qquad\text{and}\qquad p_r^2\geq p_{r-1}p_{r+1} \qquad \text{for every }1\leq r<\operatorname{mat}(D).
\]
\end{thm}

In other words, the sequence of strand endpoints $(p_r)_{0\leq r\leq \operatorname{mat}(D)}$ is concave. This result reveals an additional structural constraint on the Betti table of a skew Ferrers ideal. The paper is organized as follows. In Section~\ref{sec_betti}, we recall the notion of Betti splittings, establish splitting edges for boxes of the skew diagram, and then prove Theorem~\ref{thm_betti_formula}. In Section~\ref{sec_det}, we prove the determinantal formula in Theorem~\ref{thm:determinant}. Finally, in Section~\ref{sec_concave}, we deduce Theorem~\ref{thm:concavity} and some further consequences.

\section{Betti splittings and Betti numbers of skew Ferrers ideals}\label{sec_betti}

\subsection{Induced matchings of skew shapes} We start by analyzing the structure of the induced matchings of a skew shape $D = \lambda/\mu$. 

\begin{lem}\label{lem:matching_criterion}
Let $M = \{ (i_1,j_1),\ldots,(i_r,j_r)\}$ with $i_1 < \cdots < i_r$ be a collection of boxes of $D$. Then $M$ is an induced matching of $D$ if and only if the following conditions hold:
\[
j_k > \lambda_{i_{k+1}} \quad \text{and} \quad j_{k+1} \le \mu_{i_k} \quad \text{for } 1 \le k < r.
\]
\end{lem}
\begin{proof}
First, assume that $M$ is an induced matching. Consider the boxes $(i_k,j_k)$ and $(i_{k+1},j_{k+1})$. Since $j_k>\mu_{i_k}\ge \mu_{i_{k+1}}$ and  $(i_{k+1},j_k) \notin D$, we have $j_k > \lambda_{i_{k+1}}$. Since $j_{k+1} \le \lambda_{i_{k+1}}\le \lambda_{i_k}$ and  $(i_k,j_{k+1}) \notin D$, we have $j_{k+1} \le \mu_{i_k}$. 

Conversely, assume that these inequalities hold. Then $j_k > \lambda_{i_{k+1}}\ge   j_{k+1}$ for all $k$, so the boxes lie in distinct columns. For any $k < l$, these conditions imply $j_k > \lambda_{i_{k+1}} \ge \lambda_{i_l}$ and $j_l \le j_{k+1} \le \mu_{i_k}$; hence no cross boxes exist.
\end{proof}

For $c = (i,j) \in D$, let 
\[
D_c = \{(a,b) \in D \mid a \le \mu_j',\ b > \lambda_i\}.
\]
This is again a skew diagram, possibly empty. More precisely, after translating the column indices by $-\lambda_i$, it is obtained by restricting each of the first $\mu_j'$ rows to columns greater than $\lambda_i$. In combinatorial expressions involving $D_c$, we use this translated copy; when we form the associated ideal, however, we retain the original column indices. Thus,
\[
I_{D_c}=(x_a y_b\mid (a,b)\in D_c)\subseteq S.
\]

\begin{lem}\label{lem:matching_decomposition}
The induced matchings with bottommost box $c$ are precisely the sets $\{c\} \cup M'$ with $M' \in \mathcal{M}(D_c)$. For each such matching, 
\[
h_D(\{c\} \cup M') = h_D(c) + h_{D_c}(M').
\]
\end{lem}
\begin{proof}
The first assertion follows from Lemma~\ref{lem:matching_criterion}. We identify each box $(a,b)$ in the restricted diagram with the box $(a,b-\lambda_i)$ in its translated copy. Indeed, if $M$ is an induced matching with bottommost box $c=(i,j)$, then every other box $d=(a,b)\in M$ satisfies
\[
a<i,\qquad j\leq\mu_a,\qquad b>\lambda_i.
\]
Since $\mu$ is a partition, the condition $j\leq\mu_a$ is equivalent to $a\leq\mu_j'$. Hence, all the other boxes of $M$ belong to $D_c$.

Conversely, let  $(a,b)\in D_c$. Then $a\le \mu_j'<i$, and neither  $(a,j)$ nor $(i,b)$ belongs to $D$, since $j\le \mu_a$ and $b>\lambda_i$. Hence  adjoining $c$ to any induced matching of $D_c$ gives an induced matching of $D$ with bottommost box $c$.

Moreover, for every $d\in D_c$, the boxes to the right of $d$ in its row and the boxes above $d$ in its column are the same in $D$ and $D_c$. Thus, $h_{D_c}(d)=h_D(d)$. It follows that
\[
h_D(\{c\}\cup M')=h_D(c)+h_{D_c}(M'),
\]
as desired.
\end{proof}

\begin{cor}\label{cor:matching_decomposition}
For each $r \ge 1$, we have 
\[
\mathcal{M}_r(D) = \bigsqcup_{c \in D} \big\{ \{c\} \cup M' \mid M' \in \mathcal{M}_{r-1}(D_c) \big\}.
\]
\end{cor}
\begin{proof}
Each nonempty induced matching has a unique bottommost box, so the conclusion follows from Lemma~\ref{lem:matching_decomposition}.
\end{proof}

\subsection{Betti splittings}
Betti splittings of monomial ideals were first introduced by Francisco, Ha, and Van Tuyl in \cite{FHV}. We recall the definition and the following results about Betti splittings, following \cite{NV}.

\begin{defn}
Let $P,I,J$ be homogeneous ideals of $S$ with $P=I+J$. The decomposition $P=I+J$ is called a \emph{Betti splitting} if, for all $i,d\geq0$, we have
\[
\beta_{i,d}(P)=\beta_{i,d}(I)+\beta_{i,d}(J)+\beta_{i-1,d}(I\cap J),
\]
where $\beta_{-1,d}(I\cap J)=0$. When one of the summands is zero, we regard the decomposition as a trivial Betti splitting.
\end{defn}

\begin{defn} Let $\varphi: M \to N$ be a morphism of finitely generated graded $S$-modules. We say that $\varphi$ is $\Tor$-vanishing if for all $i \ge 0$, we have $\Tor_{i}^S(\k,\varphi) = 0$.    
\end{defn}

We have the following criterion for Betti splitting by Nguyen and Vu \cite[Lemma 3.5]{NV}.

\begin{lem}\label{lem_splitting_criterion_1} Let $I,J$ be nonzero homogeneous ideals of $S$ and $P = I+J$. The decomposition $P = I +J$ is a Betti splitting if and only if the inclusion maps $I \cap J \to I$ and $I\cap J \to J$ are $\Tor$-vanishing.    
\end{lem}

We now order the boxes from top to bottom, and in each row from right to left:
\[
(a,b) \prec (i,j) \quad \text{if and only if} \quad a < i \ \text{ or }\ (a = i \text{ and } b > j).
\]
For a box $\omega = (i,j)$, write $e_\omega = x_i y_j$, and let
\[
J_\omega = (e_\alpha \mid \alpha \in D,\ \alpha \prec \omega), \qquad I_\omega = J_\omega + (e_\omega).
\]

\begin{lem}\label{lem:splitting}
For every $\omega = (i,j) \in D$, the decomposition $I_\omega = J_\omega + (e_\omega)$ is a Betti splitting. Moreover,
\[
J_\omega : e_\omega = (x_{\mu_j'+1},\ldots,x_{i-1}) + (y_{j+1},\ldots,y_{\lambda_i}) + I_{D_\omega}.
\]
\end{lem}
\begin{proof}
Let $U=(x_{\mu_j'+1},\ldots,x_{i-1})$ and $V=(y_{j+1},\ldots,y_{\lambda_i})$. Let $L$ be the ideal generated by the monomials $e_\alpha$ corresponding to boxes in $J_\omega$ that avoid both $x_i$ and $y_j$. Then
\[
J_\omega=L+y_jU+x_iV.
\]
Furthermore, $UV\subseteq L$. Indeed, for $x_a\in U$ and $y_b\in V$, we have $\mu_a<j<b\leq\lambda_i\leq\lambda_a$. Hence, $(a,b)$ is a box in an earlier row, so $x_ay_b\in L$.

\emph{$\operatorname{Tor}$-vanishing.} Let $J_x=L+y_jU$ and $J_y=L+x_iV$. Then $J_x+J_y=J_\omega$. Moreover,
\[
J_x\cap J_y=L,
\]
since $y_jU\cap x_iV=x_iy_jUV\subseteq L$. Thus, we have an exact sequence
\[
0\longrightarrow L\longrightarrow J_x\oplus J_y\longrightarrow J_\omega\longrightarrow0.
\]
The multigraded Betti degrees of $L$ and $J_x$ do not involve $x_i$, while those of $L$ and $J_y$ do not involve $y_j$. The long exact sequence in $\operatorname{Tor}$ therefore implies that
\[
\operatorname{Tor}_p^S(\k,J_\omega)_{\mathbf w}=0
\]
for every $p\geq0$ and every multidegree $\mathbf w$ divisible by $x_iy_j$. Since $J_\omega\cap(e_\omega)=e_\omega(J_\omega:e_\omega)$, every multidegree in which $\operatorname{Tor}$ of $J_\omega\cap(e_\omega)$ is nonzero is divisible by $x_iy_j$. Moreover, the colon ideal $J_\omega:e_\omega$ is contained in the homogeneous maximal ideal, so these multidegrees are strictly larger than the multidegree of $e_\omega$. Since the only nonzero $\operatorname{Tor}$ of $(e_\omega)$ is in homological degree zero and multidegree $e_\omega$, the inclusion maps
\[
J_\omega\cap(e_\omega)\longrightarrow J_\omega
\quad\text{and}\quad
J_\omega\cap(e_\omega)\longrightarrow(e_\omega)
\]
are $\operatorname{Tor}$-vanishing. If $J_\omega=0$, the Betti splitting is immediate. Otherwise, Lemma~\ref{lem_splitting_criterion_1} shows that $I_\omega=J_\omega+(e_\omega)$ is a Betti splitting.

\emph{The colon.} We have $J_\omega:e_\omega=U+V+L$. We claim that
\[
U+V+L=U+V+I_{D_\omega}.
\]
Every box $(a,b)\in D_\omega$ gives an earlier generator $x_ay_b$ of $J_\omega$ that avoids both $x_i$ and $y_j$, so $I_{D_\omega}\subseteq L$. Conversely, consider a generator $x_ay_b$ of $L$. If it is not contained in $U$, then $a\leq\mu_j'$. Since $(a,b)\in D$, we have $b>\mu_a\geq j$. If it is also not contained in $V$, then $b>\lambda_i$. Thus $(a,b)\in D_\omega$. This proves the claimed equality.
\end{proof}

\subsection{Betti numbers}
\begin{lem}\label{lem:betti_recursion}
For $p\geq0$ and $r\geq1$, one has
\[
\beta_{p,p+r+1}(I_D)=\sum_{\omega\in D}\sum_{\ell=0}^p
\binom{h_D(\omega)}{\ell}
\beta_{p-\ell,p-\ell+r-1}(S/I_{D_\omega}).
\]
\end{lem}
\begin{proof}
Let $Q_\omega = J_\omega : e_\omega$. Since $J_\omega \cap (e_\omega) = e_\omega Q_\omega$, Lemma~\ref{lem:splitting} gives
\[
\beta_{p,d}(I_\omega) - \beta_{p,d}(J_\omega)
= \beta_{p,d}((e_\omega)) + \beta_{p-1,d-2}(Q_\omega)
= \beta_{p,d-2}(S/Q_\omega).
\]
Here, $\beta_{p,d}(I)=0$ if $p<0$. By Lemma~\ref{lem:splitting},
\[
Q_\omega=U+V+I_{D_\omega}.
\]
The variables generating $U$ and $V$ are disjoint from one another and from the variables appearing in $I_{D_\omega}$. Moreover,
\[
|U|+|V|=i-1-\mu_j'+\lambda_i-j=h_D(\omega).
\]
Consequently, a minimal free resolution of $S/Q_\omega$ is the tensor product of the Koszul resolution on these $h_D(\omega)$ variables and a minimal free resolution of $S/I_{D_\omega}$. We therefore obtain
\[
\beta_{p,d-2}(S/Q_\omega) = \sum_{\ell=0}^p \binom{h_D(\omega)}{\ell} \beta_{p-\ell,d-2-\ell}(S/I_{D_\omega}).
\]
As the boxes are considered in the prescribed order, the ideals $I_\omega$ are obtained successively by adjoining one generator at a time, starting with the zero ideal and ending with $I_D$. Thus, summing the differences $\beta_{p,d}(I_\omega)-\beta_{p,d}(J_\omega)$ over all $\omega\in D$ telescopes to $\beta_{p,d}(I_D)$, which gives the desired formula.
\end{proof}

\begin{proof}[Proof of Theorem~\ref{thm_betti_formula}]
We induct on $r$ over all skew diagrams, including the empty one. For $r=1$, the formula in Lemma~\ref{lem:betti_recursion} involves $\beta_{p-\ell,p-\ell}(S/I_{D_\omega})$ on the right-hand side, which is nonzero only if $\ell = p$. This gives
\[
\beta_{p,p+2}(I_D) = \sum_{\omega \in D} \binom{h_D(\omega)}{p},
\]
which matches the formula in Theorem~\ref{thm_betti_formula} since $\mathcal{M}_1(D)$ is the set of boxes of $D$.

For $r \ge 2$, by the induction hypothesis, we have
\[
\beta_{a,a+r-1}(S/I_{D_\omega})
= \beta_{a-1,a+r-1}(I_{D_\omega})
= \sum_{M' \in \mathcal{M}_{r-1}(D_\omega)} \binom{h_{D_\omega}(M')}{a-r+1}.
\]
Substituting $a = p-\ell$ into Lemma~\ref{lem:betti_recursion} and interchanging the finite sums, we obtain
\begin{align*}
\beta_{p,p+r+1}(I_D)
&= \sum_{\omega \in D} \sum_{M' \in \mathcal{M}_{r-1}(D_\omega)} \sum_{\ell = 0}^{p} \binom{h_D(\omega)}{\ell} \binom{h_{D_\omega}(M')}{p-r+1-\ell} \\
&= \sum_{\omega \in D} \sum_{M' \in \mathcal{M}_{r-1}(D_\omega)} \binom{h_D(\omega) + h_{D_\omega}(M')}{p-r+1}.
\end{align*}
The second equality follows from Vandermonde's identity. By Lemma~\ref{lem:matching_decomposition} and Corollary~\ref{cor:matching_decomposition}, the conclusion follows.
\end{proof}

As a consequence, we recover the formula of Corso and Nagel \cite[Theorem 2.1]{CN} for the Betti numbers of Ferrers ideals.

\begin{cor}\label{cor:ferrers}
Assume that $\mu=(0,\ldots,0)$, so that $D=\lambda$ is a Ferrers diagram. Then $I_\lambda$ has a $2$-linear resolution, and for every $p\geq0$,
\[
\beta_{p,p+2}(I_\lambda)=\sum_{i=1}^n\binom{\lambda_i+i-1}{p+1}-\binom{n}{p+2}.
\]
In particular, $\pd(S/I_\lambda)=\max\{\lambda_i+i-1\mid 1\leq i\leq n\}$.
\end{cor}
\begin{proof}
Since $\mu=(0,\ldots,0)$, the condition $j_{k+1}\leq\mu_{i_k}$ in Lemma~\ref{lem:matching_criterion} is never satisfied. Hence, $\mathcal{M}_r(D)=\emptyset$ for all $r\geq2$, and Theorem~\ref{thm_betti_formula} gives $\beta_{p,p+r+1}(I_\lambda)=0$ for all $p\geq0$ and $r\geq2$. Since $I_\lambda$ is generated in degree two, its resolution is $2$-linear.

The set $\mathcal{M}_1(D)$ consists of the boxes $(i,j)$ with $1\leq i\leq n$ and $1\leq j\leq\lambda_i$. Since $\mu_j'=0$ for all $j\geq1$, we have $h_D(i,j)=\lambda_i-j+i-1$. For fixed $i$, these numbers run from $i-1$ to $\lambda_i+i-2$. Therefore, Theorem~\ref{thm_betti_formula} gives
\begin{align*}
\beta_{p,p+2}(I_\lambda)
&=\sum_{i=1}^n\sum_{h=i-1}^{\lambda_i+i-2}\binom{h}{p}
=\sum_{i=1}^n\left[\binom{\lambda_i+i-1}{p+1}-\binom{i-1}{p+1}\right]\\
&=\sum_{i=1}^n\binom{\lambda_i+i-1}{p+1}-\binom{n}{p+2}.
\end{align*}
By the first equality, $\beta_{p,p+2}(I_\lambda)\neq0$ if and only if $p\leq\lambda_i+i-2$ for some $i$. Hence, $\pd(I_\lambda)=\max_i(\lambda_i+i-2)$, and the last assertion follows.
\end{proof}

\section{A determinantal formula for the Betti polynomial}\label{sec_det}
We set up some auxiliary notation. For a fixed $r$, define
\[
F_r(q) = \sum_{M \in \mathcal{M}_r(D)} q^{h_D(M)}, \qquad F_D(u,q) = \sum_{r \ge 0} F_r(q) u^r.
\]
\begin{lem}\label{lem:P_vs_F}
We have
\[
P_D(s,t) = F_D(st^2, 1+st).
\]
\end{lem}
\begin{proof}
For $r\geq1$ and $p\geq1$, the standard exact sequence associated to $I_D\subseteq S$ gives
\[
\beta_{p,p+r}(S/I_D)=\beta_{p-1,p+r}(I_D).
\]
For $p=0$ and $r\geq1$, both sides of the desired formula vanish. For $r=0$, the only nonzero Betti number is $\beta_{0,0}(S/I_D)=1$, which is represented by the empty matching. Thus, applying Theorem~\ref{thm_betti_formula} gives
\[
\beta_{p,p+r}(S/I_D)=\sum_{M\in\mathcal{M}_r(D)}\binom{h_D(M)}{p-r}
\qquad\text{for }p,r\geq0.
\]
Writing $p = r + \ell$, we deduce that
\begin{align*}
P_D(s,t) &= \sum_{r \ge 0} \sum_{M \in \mathcal{M}_r(D)} (st^2)^r \sum_{\ell \ge 0} \binom{h_D(M)}{\ell} (st)^\ell \\
&= \sum_{r \ge 0} (st^2)^r F_r(1+st) = F_D(st^2, 1+st).   
\end{align*}
The conclusion follows.
\end{proof}

We define  $n\times m$ matrices $A=A(q)$ and $B=B(q)$ by  
\[
A_{ij} = \begin{cases} q^{\lambda_i - j} & \text{if } j \le \lambda_i, \\ 0 & \text{if } j > \lambda_i, \end{cases}
\qquad
B_{ij} = \begin{cases} q^{i - 1 - \mu_j'} & \text{if } j > \mu_i, \\ 0 & \text{if } j \le \mu_i. \end{cases}
\]
A direct computation gives $K_D(q)=A(q)B(q)^T$. We now establish the following formula for the minors of these matrices.

\begin{lem}\label{lem:minors}
With the columns ordered decreasingly, every square minor of $A$ or $B$ is zero or a monomial with coefficient $1$. Let $R = \{i_1 < \cdots < i_r\}$ and $C = \{j_1 > \cdots > j_r\}$ be subsets of  $[n]$ and $[m]$, respectively, listed in the order of the rows and columns of the minors. Then
\[
\det(A_{R,C})\det(B_{R,C}) = \begin{cases} q^{h_D(M)} & \text{if } M = \{(i_k,j_k) \mid 1 \le k \le r\} \in \mathcal{M}_r(D), \\ 0 & \text{otherwise}. \end{cases}
\]
\end{lem}
\begin{proof}
First, set $q=1$. Since $j_1>\cdots>j_r$, each row of $A(1)_{R,C}$ consists of zeros followed by ones, and the lengths of these terminal runs weakly decrease down the rows. For the determinant to be nonzero, no row can be zero and no two rows can be identical. Thus, the $r$ run lengths must be $r,r-1,\ldots,1$. In this case the matrix is upper triangular with diagonal entries equal to $1$. Equivalently, $\det(A(1)_{R,C})=1$ precisely when
\[
j_k \le \lambda_{i_k} \quad (1 \le k \le r)
\qquad \text{and} \qquad
j_k > \lambda_{i_{k+1}} \quad (1 \le k < r).
\]
For $B(1)_{R,C}$, the runs of ones are initial segments of weakly increasing length. The only possible nonsingular pattern has lengths $1,\ldots,r$; in this case the matrix is lower triangular with diagonal entries equal to $1$. Thus, $\det(B(1)_{R,C})=1$ precisely when
\[
j_k > \mu_{i_k} \quad (1 \le k \le r)
\qquad \text{and} \qquad
j_{k+1} \le \mu_{i_k} \quad (1 \le k < r).
\]
For general $q$, every nonzero term in the determinant expansion of $A_{R,C}$ has the same power of $q$, namely $q^{\sum_k\lambda_{i_k}-\sum_kj_k}$; similarly, every nonzero term for $B_{R,C}$ has the same power $q^{\sum_k(i_k-1-\mu'_{j_k})}$. Thus, each minor is either zero or a monomial with coefficient $1$. When both patterns occur, their product is
\[
q^{\sum_{k=1}^r(\lambda_{i_k}-j_k+i_k-1-\mu'_{j_k})}
=q^{h_D(M)},
\]
where $M=\{(i_k,j_k):1\leq k\leq r\}$. The two sets of conditions are exactly the conditions in Lemma~\ref{lem:matching_criterion}, together with the requirement that the chosen boxes belong to $D$. This proves the assertion.
\end{proof}

\begin{proof}[Proof of Theorem~\ref{thm:determinant}]
Let $K = K_D(q)$. We have
\[
\det(\operatorname{Id}_n + uK) = \sum_{R \subseteq [n]} u^{|R|} \det(K_{R,R}).
\]
For $|R|=r$, the Cauchy--Binet formula \cite[Section 0.8]{HJ}, using the same decreasing order for the intermediate column set in both minors, gives
\[
\det(K_{R,R}) = \sum_{\substack{C \subseteq [m] \\ |C| = r}} \det(A_{R,C}) \det(B_{R,C})
= \sum_{\substack{M \in \mathcal{M}_r(D) \\ \operatorname{rows}(M) = R}} q^{h_D(M)}.
\]
Summing over $R$ yields the identity
$$\det\big(\operatorname{Id}_n+uK_D(q)\big) = F_D(u,q).$$
Applying Lemma~\ref{lem:P_vs_F} with $u = st^2$ and $q = 1 + st$ completes the proof.
\end{proof}

\section{The shape of the Betti table}\label{sec_concave}
In this section, we establish Theorem~\ref{thm:concavity} using the determinantal formula. We first record a preparatory lemma.

\begin{lem}\label{lem:nonnegative}
For every real number $q > 0$, the polynomial $F_D(u,q)$ in $u$ has only real negative roots.
\end{lem}
\begin{proof}
We show that $K_D(q)$ is totally nonnegative; that is, all of its square minors are nonnegative. For row subsets $R,T\subseteq[n]$ of the same cardinality, the Cauchy--Binet formula \cite[Section 0.8]{HJ} gives
\[
\det K_D(q)_{R,T}=\sum_{\substack{C\subseteq[m]\\ |C|=|R|}}
\det A_{R,C}\det B_{T,C}.
\]
Every summand is nonnegative by Lemma~\ref{lem:minors}. Thus, $K_D(q)$ is totally nonnegative. By the Gantmacher--Krein theorem \cite[Section~5.2]{FJ}, all eigenvalues $\rho_1,\ldots,\rho_n$ of $K_D(q)$ are real and nonnegative. Hence,
\[
F_D(u,q)=\det(\operatorname{Id}_n+uK_D(q))
=\prod_{i=1}^n(1+\rho_i u),
\]
so every zero of $F_D(u,q)$ is real and negative. (Zero eigenvalues contribute constant factors.)
\end{proof}

\begin{proof}[Proof of Theorem~\ref{thm:concavity}]
For $0 \le r \le \nu = \operatorname{mat}(D)$, set
\[
H_r = \deg_q F_r(q) = \max_{M \in \mathcal{M}_r(D)} h_D(M).
\]
A matching of weight $H_r$ contributes $\binom{H_r}{p-r}>0$ for every integer $r\leq p\leq r+H_r$. Outside this interval, every summand vanishes. Hence,
\[
S_r=[r,r+H_r]\cap\mathbb Z
\qquad\text{and}\qquad p_r=r+H_r.
\]

Fix a real number $q>0$. Since there is an induced matching of every size from $0$ to $\nu$, we have $F_r(q)>0$ for $0\leq r\leq\nu$. In particular, the degree of $F_D(u,q)$ in $u$ is $\nu$. Applying Newton's inequalities to this real-rooted polynomial gives
\[
F_r(q)^2\geq F_{r-1}(q)F_{r+1}(q)
\]
for $1\leq r<\nu$. If $2H_r<H_{r-1}+H_{r+1}$, then
\[
\frac{F_r(q)^2}{F_{r-1}(q)F_{r+1}(q)}\longrightarrow0
\qquad\text{as }q\longrightarrow\infty,
\]
since all leading coefficients are positive. This contradicts the preceding inequality. Therefore,
\[
2H_r\geq H_{r-1}+H_{r+1}.
\]
It follows that
\[
p_r=r+H_r\geq\frac{p_{r-1}+p_{r+1}}2
\geq\sqrt{p_{r-1}p_{r+1}},
\]
where the last inequality follows from the arithmetic--geometric mean inequality and the nonnegativity of the $p_i$. This proves both concavity and log-concavity.
\end{proof}

\begin{rem}
The strands of the Betti tables of edge ideals are in general not connected \cite{AN}. Thus, the connectedness of the strands and the concavity of their endpoints for skew Ferrers ideals provide additional structural properties of their Betti tables. It would be interesting to determine for which other classes of ideals these properties hold.
\end{rem}

\begin{exam}
Let $\lambda = (4,3,2)$ and $\mu = (2,1,0)$. Then
\[
A = \begin{pmatrix}
1 & q & q^2 & q^3 \\
0 & 1 & q & q^2 \\
0 & 0 & 1 & q
\end{pmatrix},
\qquad
B = \begin{pmatrix}
1 & 1 & 0 & 0 \\
q & q & 1 & 0 \\
q^2 & q^2 & q & 1
\end{pmatrix}.
\]
Hence,
\[
K_D(q) = \begin{pmatrix}
1 + q & q + 2q^2 & q^2 + 3q^3 \\
1 & 2q & 3q^2 \\
0 & 1 & 2q
\end{pmatrix}.
\]
Thus, $\det\big(\operatorname{Id}_3+uK_D(q)\big) =1 +(1+5q)u+(3q+3q^2)u^2,$ and Theorem \ref{thm:determinant} gives
\[
P_D(s,t) = 1 + 6st^2 + 5s^2t^3 + 6s^2t^4 + 9s^3t^5 + 3s^4t^6.
\]
\end{exam}
\section*{Acknowledgments} Thanh Vu is partially supported by the National Foundation for Science and Technology Development under grant number Nafosted/101/10104/2026/1279.


\end{document}